\documentclass[11pt,reqno]{amsart}
\usepackage{xcolor}
\usepackage{graphicx}
\usepackage[T1]{fontenc}
\usepackage{amsmath,amssymb,amsthm, mathtools}
\usepackage{esint}
\usepackage[a4paper,margin=2.8cm]{geometry}
\usepackage{tikz}
\usetikzlibrary{patterns}
\usepackage{subcaption}
\usepackage{mleftright} 
\usepackage{bbm}
\usepackage{needspace}
\usepackage[most]{tcolorbox}
\definecolor{noteteal}{HTML}{1B7F79}
\mleftright

\usepackage[colorlinks=true,
            linkcolor=blue,
            citecolor=blue,
            urlcolor=blue]{hyperref}

\usepackage[backend=biber,
style=alphabetic,
sorting=nyt,
maxbibnames=10,
maxcitenames=10,
giveninits=true,
doi=false,
url=false]{biblatex}

\DeclareFieldFormat[article]{journaltitle}{#1}
\DeclareFieldFormat[book]{title}{#1}

\renewbibmacro{in:}{%
  \ifentrytype{article}{}{\printtext{\bibstring{in}\intitlepunct}}}

 \AtEveryBibitem{\clearfield{pubstate}}

\numberwithin{equation}{section}

\newcommand{\R}{\mathbb{R}}
\newcommand{\Z}{\mathbb{Z}}

\newcommand{\dist}[2]{\operatorname{dist} ( #1, #2 )}

\newcommand{\defeq}{\vcentcolon =}

\newcommand{\abs}[1]{\lvert #1 \rvert}
\newcommand{\norm}[1]{\lVert #1 \rVert}
\newcommand{\supp}{\operatorname{supp}}

\newcommand{\1}{\mathbf{1}}
\newcommand{\one}{\mathbf{1}}
\newcommand{\U}{\mathcal{U}}

\theoremstyle{plain}
\newtheorem{thm}{Theorem}[section]

\newtheorem{lem}[thm]{Lemma}
\newtheorem{prop}[thm]{Proposition}

\theoremstyle{definition}

\theoremstyle{remark}
\newtheorem{rem}[thm]{Remark}

\numberwithin{equation}{section}
\begin{document}

\title[A simple proof of the fractal uncertainty principle over $\R^d$]{A simple proof of the fractal uncertainty principle over $\R^d$}

\author[V. Badalucco]{Valentino Badalucco}
\address{
    Département de Mathématiques et Applications, École Normale Supérieure, Université PSL, 45, rue d'Ulm 75005 Paris, France
}
\email{valentino.badalucco@ens.fr}
\author[L. Franchi]{Leonardo Franchi}
\address{
Department of Pure Mathematics and Mathematical Statistics,
Centre for Mathematical Sciences,
Wilberforce Road,
Cambridge CB3 0WA,
United Kingdom
}
\email{lf511@cam.ac.uk}

\begin{abstract}
We give an elementary proof of Cohen's fractal uncertainty
principle in higher dimensions.
\end{abstract}

\maketitle
\vspace{-0.8cm}

\section{Introduction}
The goal of this paper is to present a new proof of the high-dimensional fractal uncertainty principle (FUP) proved by Cohen \cite{CohenHigherDimFUP} and thus also a proof of the celebrated one-dimensional result of Bourgain and Dyatlov \cite{BourgainDyatlov2018}.
For further background on the fractal uncertainty principle over the reals and its applications in quantum chaos, see, for example, \cite{DyatlovZahl2016,DyatlovJin2018,Dyatlov2019,
DyatlovJinNonnenmacher2022,DyatlovCohenNotes2023,DyatlovICM2023,Kim2026}.

To make precise what we mean by a fractal set, we introduce two notions of porosity.

Given a porosity parameter $\nu>0$ and two scales
$0\leq\alpha_1<\alpha_2$, we say that a set $E\subset\R^d$
is $\nu$-porous on balls from scales $\alpha_1$ to $\alpha_2$
if for every ball $B$ of diameter $R>0$ with
$\alpha_1\leq R\leq\alpha_2$, we can find a ball
$B'\subset B$ of radius $\nu R$ disjoint from $E$.
Porosity on lines is the stronger condition in which,
for every such ball $B$ and every prescribed diameter of $B$,
the center of $B'$ is required to lie on that diameter.
We can now state the main theorem.
\begin{thm}[Fractal uncertainty principle]\label{thm:fup}
    Let $d\geq 1$, $0<h<1$, $X\subset [-1,1]^d$, and $Y\subset [-h^{-1},h^{-1}]^d$. Suppose that $X$ is $\nu$-porous on balls from scales $h$ to $1$ and $Y$ is $\nu$-porous on lines from scales $1$ to $h^{-1}$. Then there exists a constant $\beta>0$ depending only on $d$ and $\nu$ such that, for every $f\in L^2(\R^d)$, we have
    \[
     \supp \hat f \subset Y \implies \norm{\one_X f}_2 \lesssim_{\nu,d} h^\beta \norm{f}_2.
    \]
\end{thm}
We acknowledge that Zhenhao Li and Zhongkai Tao independently obtained another simple proof of the fractal uncertainty principle, which will appear in a forthcoming work.

A standard approach to proving the FUP is to first establish
a quantitative unique continuation principle, as in the next proposition, and then iterate it at different scales.
\begin{prop}\label{prop:dual-well-spaced}
    Let $0<r<\frac{1}{2}$ be fixed. Inside each cube
    $Q_k\defeq k+[-\frac12,\frac12)^d$, $k\in\Z^d$,
    we choose a ball $\U_k=B(x_k,r)$ and set
    $\U\defeq\bigcup_{k\in\Z^d}\U_k$.
    Let $S\subseteq\R^d$ be $\nu$-porous on lines from scales
    $1$ to $R$, where $R$ is sufficiently large depending
    only on $d,\nu,r$. Then, for every $u\in L^2(\R^d)$, we have
    \[
        \supp \hat u\subseteq S \implies
        \int_\U \abs{u}^2 dx
        \gtrsim_{d,\nu,r}\int_{\R^d}\abs{u}^2 dx.
    \]
\end{prop}
The above quantitative unique continuation principle goes
back to Bourgain and Dyatlov
\cite[Proposition 3.3]{BourgainDyatlov2018} in dimension one
and was extended to higher dimensions by Han and Schlag
\cite[Corollary 4.2]{HanSchlag2020}.
See also the discussion following Theorem 1.6 in
\cite{CohenHigherDimFUP} and, for a generalization in
dimension one, \cite{JayeMitkovski2022}.

We give a new proof of this result without using the
Beurling-Malliavin theorem or any tools from complex analysis.
In fact, we prove the following stronger weighted version,
which is easier to iterate.
\begin{prop}\label{prop:weighted-well-spaced}
    Let $0<r<\frac{1}{2}$ be fixed. Inside each cube
    $Q_k\defeq k+[-\frac12,\frac12)^d$, $k\in\Z^d$,
    we choose a ball $\U_k=B(x_k,r)$ and set
    $\U\defeq\bigcup_{k\in\Z^d}\U_k$.
    Let $S\subseteq\R^d$ be $\nu$-porous on lines from scales
    $1$ to $R$, where $R$ is sufficiently large depending
    only on $d,\nu,r$. Then, for every nonempty set
    $F\subseteq\R^d$ and every $u\in L^2(\R^d)$, we have
    \[
        \supp \hat u\subseteq S \implies
        \int_\U \frac{\abs{u(x)}^2}{1+\dist{x}{F}}dx
        \gtrsim_{d,\nu,r}
        \int_{\R^d}\frac{\abs{u(x)}^2}{1+\dist{x}{F}}dx.
    \]
\end{prop}
The idea of the proof is to show that, on each cube $Q_k$,
the $L^2$ mass of the function is controlled, up to a small
error, by its $L^2$ mass on the ball $\U_k$. To do this, we
quantify how much the $L^2$ norm of the function can increase
when passing from a ball to a slightly larger one. A crucial
role is played by a quantitative version of the
Logvinenko--Sereda theorem \cite{LogvinenkoSereda1974}
due to Kovrijkine \cite{Kovrijkine2001}, which gives a lower bound for the $L^2$ norm of a function on a thick set if the function is Fourier supported on an interval.
\medskip

Finally, our proof improves the quantitative dependence of
the exponent $\beta$ on the porosity parameter $\nu$ compared
with previous results \cite{JinZhang2020,DyatlovJinNonnenmacher2022,JZZ26}.
More precisely, keeping track of the constants in our proof,
one can take, for some constant $C_d$, depending only on the dimension $d$,
\[
\beta(\nu,d) = \exp\left(-\exp\left(
\frac{C_d|\log\nu|^4}{\nu^2}
\right)\right).
\]
This improves the previously obtained triple-exponential
dependence to a double-exponential one.
\subsection*{AI declaration}
This paper builds on an unfinished project of the authors in trying to use their ideas from the proof of the fractal uncertainty principle in the $p$-adics to give a new proof of the FUP, which we stopped at the start of October. Recently, we shared our notes and ideas with an LLM, which suggested a clever change of parameters which loosely consists of what the authors reformulated into Lemma \ref{lem:chebychev}, concluding the proof. During revision, we also used an LLM to find a shorter proof of the standard iteration result, following from the fact that our proof of Proposition \ref{prop:dual-well-spaced} could be adapted to yield a slightly stronger result. The paper was written entirely by the authors. An LLM was used only to generate Figure \ref{fig:balls} and to perform minor copyediting of the final draft.
\subsection*{Acknowledgements}
We are indebted to Alex Cohen for multiple discussions on these topics and for his deep advice and insights, as well as for his comments on a previous draft.
The second author acknowledges support from the Isaac Newton Trust through a Trinity Cambridge Research Studentship.
\section{Quantitative unique continuation}
Given a set $S\subseteq\R^d$ and $\rho>0$, we denote by
\[
    S(\rho)\defeq\{x\in\R^d:\dist{x}{S}\leq\rho\}
\]
the $\rho$-neighborhood of $S$.

This section is dedicated to the proof of Proposition \ref{prop:weighted-well-spaced}. To prove this proposition, we want to bound the mass of a function on each cube $Q_k$ by its mass on the ball $\U_k$, up to a small error. Namely, given a function $g$ with $\supp \hat g \subset S(1)$, we have
\[
    \norm{g}_{L^2(Q_k)}\leq
    A_J \norm{g}_{L^2(\U_k)} + \varepsilon \norm{g}_2,
\]
where $\varepsilon$ and $A_J$ are constants defined later. This is essentially the same statement as Proposition \ref{prop:dual-well-spaced}, but localized to a single $k$ and Proposition \ref{prop:weighted-well-spaced} follows
easily from it.

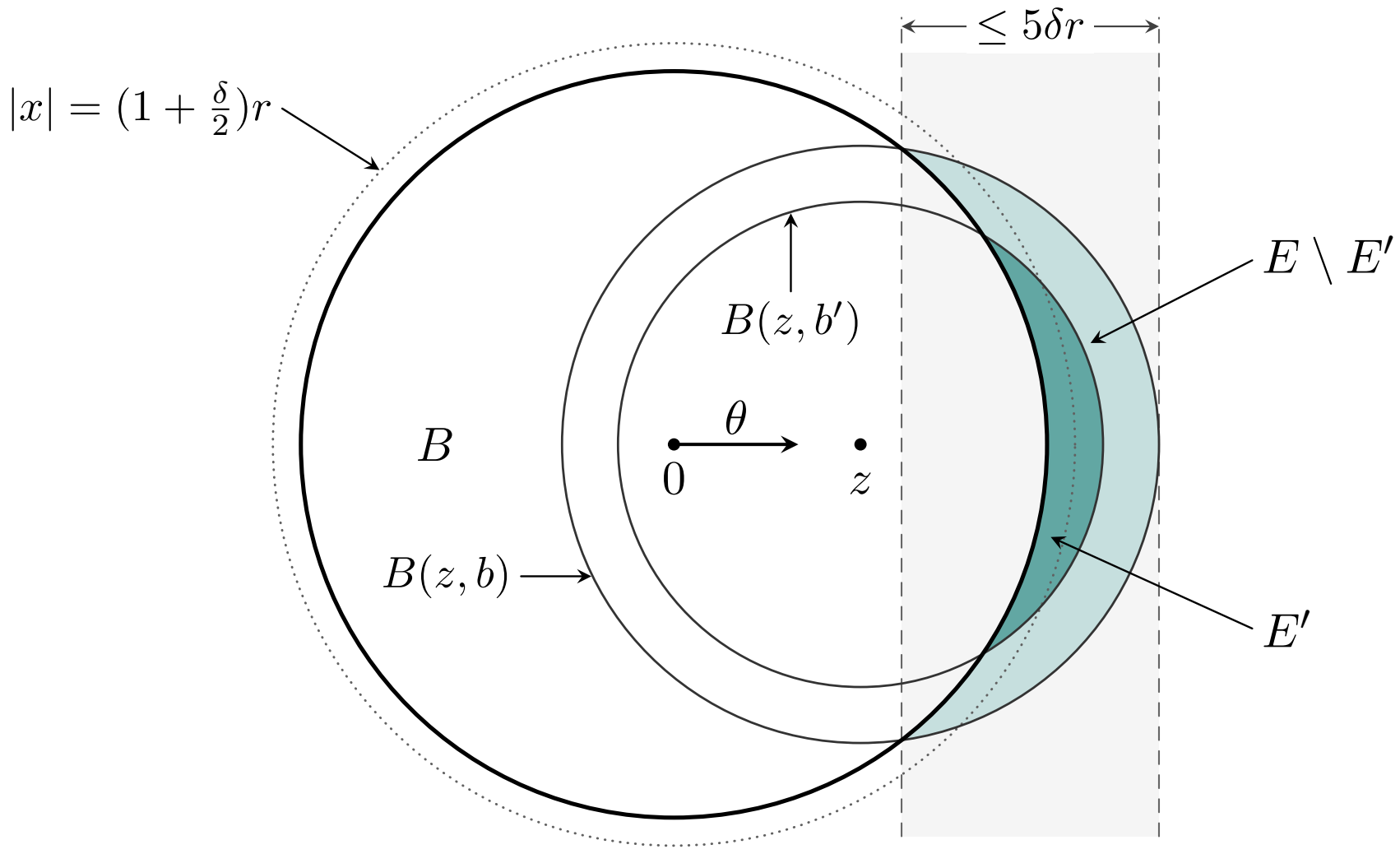
\begin{figure}
\centering
\begin{tikzpicture}[
    >=stealth, line cap=round,
    guide/.style={black!60, line width=0.4pt, dash pattern=on 3pt off 2.5pt},
    leader/.style={->, line width=0.45pt, shorten >=0.3pt},
    boundary/.style={line width=0.52pt, black!80},
    every node/.style={inner sep=2pt}
]
  \providecolor{noteteal}{RGB}{27,126,121}
  \coordinate (O) at (0,0);
  \coordinate (Z) at (1.5,0);

  \fill[black!4] (1.83,-3.15) rectangle (3.9,3.15);
  \foreach \x in {1.83,3.9}
    \draw[guide] (\x,-3.15) -- (\x,3.43);
  \draw[<->,black!75] (1.83,3.36) -- (3.9,3.36)
    node[midway,fill=white,text=black,font=\small] {$\leq 5\delta r$};

  \begin{scope}[even odd rule]
    \clip (-3.3,-3.25) rectangle (4,3.25) (O) circle (3);
    \fill[noteteal!25] (Z) circle (2.4);
    \fill[noteteal!69] (Z) circle (1.95);
  \end{scope}

  \draw[black!62, line width=0.55pt, dash pattern=on 0pt off 1.65pt] (O) circle (3.225);
  \draw[boundary] (Z) circle (2.4);
  \draw[boundary] (Z) circle (1.95);
  \draw[line width=0.95pt] (O) circle (3);

  \draw[->,line width=0.75pt] (O) -- (1,0) node[midway,above] {$\theta$};
  \fill (O) circle (1.4pt) node[below=2pt,text height=1.5ex] {$0$};
  \fill (Z) circle (1.4pt) node[below=2pt,text height=1.5ex] {$z$};

  \node at (-1.92,0) {$B$};
  \draw[leader] (0.94,1.23) node[below,font=\small] {$B(z,b')$} -- (0.94,1.868);
  \draw[leader] (-1.23,-1.06) node[left,font=\small] {$B(z,b)$} -- (-0.653,-1.06);
  \draw[leader] (-3.15,2.70) node[left,font=\small]
    {$|x|=(1+\frac{\delta}{2})r$} -- (137:3.225);
  \draw[leader] (4.65,1.48) node[right] {$E\setminus E'$} -- (3.34,0.81);
  \draw[leader] (4.65,-1.48) node[right] {$E'$} -- (3.02,-0.74);
\end{tikzpicture}
\caption{The caps $E=B(z,b)\setminus B$ (shaded) and $E'=B(z,b')\setminus B$ (dark teal).}
\label{fig:balls}
\end{figure}

We prove this inequality by iterating an estimate quantifying
how the $L^2$-mass of $g$ changes when we slightly enlarge
the ball over which we integrate.
\begin{lem}\label{lem:balls}
    Let $S\subseteq\R^d$ be $\nu$-porous on lines at a scale
    $\ell\geq 4/\nu$ and let $r>0$ be such that $r\ell$
    is sufficiently large depending only on $d,\nu$.
    Then, for every $g\in L^2(\R^d)$ with
    $\supp\hat g\subseteq S(1)$ and every $y\in\R^d$, we have
    \begin{equation}\label{eq:enlargement}
        \norm{g}_{L^2(B(y,(1+\delta/2)r))}
        \leq e^{Cr\ell}\norm{g}_{L^2(B(y,r))}
        +e^{-cr\ell}\norm{g}_2,
    \end{equation}
    where $c,C>0$ and $0<\delta<1/16$ depend only on $d,\nu$.
\end{lem}
Before proving this lemma, we introduce some notation and a few auxiliary results.
By translation, we may assume that $y=0$. Fixing a unit vector $\theta$, we set $B\defeq B(0,r)$, $z\defeq r\theta/2$, $b\defeq(1/2+2\delta)r$, $b'\defeq(1/2+\delta)r$ and
\[
    E\defeq B(z,b)\setminus B,\quad
    E'\defeq B(z,b')\setminus B,
\]
which are pictured in Figure \ref{fig:balls}. We find that $E$ is contained in the slab $(1-2\delta-4\delta^2)r<x\cdot\theta<(1+2\delta)r$, which has width at most $5\delta r$.

The idea is that a thinned complement $\Omega$ of $S$ is in a specific sense "thick" on each segment, and this gives a bound for the mass of $g$ that lies on the set $E'$. Summing over finitely many caps (that is, choices of $\theta$) will yield the lemma.

We first state an important result, a quantitative version of the Logvinenko-Sereda theorem \cite{LogvinenkoSereda1974} due to Kovrijkine \cite{Kovrijkine2001}. See Appendix \ref{sketch-ls} for a sketch of the proof.
\begin{thm}\label{thm:thick}
    There is an absolute constant $C_K\geq 1$ with the following
    property. Let $\gamma\in(0,1]$ and $\ell>0$, and let
    $\mathcal T\subseteq\R$ be a measurable set such that
    $|\mathcal T\cap I|\geq\gamma\ell$ for every interval $I$
    of length $\ell$. Such a set is called $(\gamma,\ell)$-thick.

    If $q\in L^2(\R)$ and $\hat q$ is supported in an interval
    of length $\lambda$, then
    \[
        \norm{q}_{L^2(\mathcal T)}
        \geq \left(\frac{\gamma}{C_K}\right)^{C_K(\ell\lambda+1)}
        \norm{q}_{L^2(\R)}.
    \]
\end{thm}
We now use the fact that $E$ is contained in a thin slab to
obtain the following consequence of Theorem \ref{thm:thick}.
\begin{lem}\label{lem:slab}
    Let $\Omega\defeq\R^d\setminus S(\nu\ell/2)$. There exists $C_\nu$ such that for $h\in L^2(E)$,
    \[
        \norm{h}_{L^2(E)}\leq e^{C_\nu (1+\delta r \ell)}\norm{\hat h}_{L^2(\Omega)}.
    \]
\end{lem}
\begin{proof}
We first show that $\Omega$ is $(\nu/4,\ell)$-thick
on every line. Let $I$ be a segment of length $\ell$. By porosity there is $\xi_0\in I$ such that $B(\xi_0,\nu\ell)$ is disjoint from $S$. The ball $B(\xi_0,\nu\ell/4)$ is inside $\Omega$, and a subsegment of $I$ of length at least $\nu\ell/4$ is also inside $\Omega$. This means that
\[
    |I\cap\Omega|\geq\frac{\nu}{4}\ell
    \qquad\text{for every segment $I$ of length $\ell$.}
\]
We now slice $\hat h$ along $\theta$ and use the thickness result on each line parallel to $\theta$.
Write $x=s\theta+x'$ and $\xi=\tau\theta+\xi'$, with $s,\tau\in\R$ and $x',\xi'\in\theta^\perp\cong\R^{d-1}$ (for $d=1$ this is trivial). For $h\in L^2(E)$ define the partial Fourier transform in $x'$ as
\[
    h_{\xi'}(s)=\int_{\theta^\perp}
    h(s\theta+x')e^{-2\pi i x'\cdot\xi'}dx'.
\]
We can see that the support in the first variable is contained in an interval of length at most $5\delta r$ (the slice of the slab), and that we can write
\[
    \hat h(\tau\theta+\xi')
    =\int_\R h_{\xi'}(s)e^{-2\pi i s\tau}ds,
\]
that is, the Fourier transform of $h_{\xi'}$ in the real variable $s$.
Fix $\xi'$ and define $\mathcal T_{\xi'}\defeq\{\tau:\tau\theta+\xi'\in\Omega\}$. Theorem \ref{thm:thick} applied with thickness $\nu/4$ and $\lambda=5\delta r$ yields
\[
    \int_{\mathcal T_{\xi'}}\abs{\hat h(\tau\theta+\xi')}^2 d\tau
    \geq
    \left(\frac{\nu}{4C_K}\right)^{2C_K(5\delta r\ell+1)}
    \int_\R\abs{\hat h(\tau\theta+\xi')}^2 d\tau.
\]
Choosing $C_\nu\defeq 5C_K\log\frac{4C_K}{\nu}$, integrating in the remaining variables, and using Plancherel's theorem gives
\[
    \norm{\hat h}_2
    \leq e^{C_\nu(1+\delta r\ell)}\norm{\hat h}_{L^2(\Omega)}.
\]

\end{proof}
The inspiration behind this lemma comes from the proof
of the $p$-adic fractal uncertainty principle (see
\cite[Proposition 3.7]{BadaluccoFranchi}).
In both cases, the idea is to control a function supported
on a small set by sampling its Fourier transform in the
holes of the prescribed Fourier support.
Here the width of the slab containing $E$ plays the role
of the cardinality of the set in the discrete case, and
the Logvinenko--Sereda theorem replaces the sampling result
of Osgood, Siripuram and Wu \cite{OSW}. For a more general use of Logvinenko-Sereda-type estimates, see \cite{GreenJayeMitkovski2022}.

\medskip
We now construct an auxiliary function $w$, as is usually done
in the context of fractal uncertainty principles. Its role is
to amplify the mass of $g$ on $E'$ while keeping the Fourier
support of $wg$ disjoint from $\Omega$.
\begin{lem}\label{lem:chebychev}
    For every integer $n\geq 1$, there exists a function $w$ such that
    \begin{enumerate}
        \item\label{chebychev:1} $\abs{w}\leq 1$ outside $B(z,b)$;
        \item\label{chebychev:2} $w\geq \frac12 e^{c_d n\sqrt{\delta}}$
        on $B(z,b')$, and hence on $E'$;
        \item\label{chebychev:3} $\norm{w}_\infty\leq 4^n$;
        \item\label{chebychev:4} $\hat w$ is a finite measure
        with support in $B(0,n/b)$.
    \end{enumerate}
\end{lem}
\begin{proof}
 We start by recalling that the $n$-th Chebyshev polynomial $T_n$ satisfies
 \[
        T_n(\cos t)=\cos(nt),\qquad
        T_n(\cosh t)=\cosh(nt).
    \]
   In particular, $\abs{T_n}\leq 1$ on $[-1,1]$ and, since
    $\operatorname{arcosh}(1+t)\sim\sqrt{t}$ for $0<t\leq 1$,
    we have
    \[
        T_n(1+t)\geq\frac12 e^{cn\sqrt{t}}.
    \]
Take a nonnegative Schwartz function $\psi$ such that
    \[
        \supp\hat\psi\subset B(0,1),\qquad
        \inf_{B(0,1)}\psi>0,\qquad
        (1+\abs{x}^2)\psi(x)\leq 1.
    \] 
We now set
\[
    F(x)\defeq 1+(1-\abs{x}^2)\psi(x),
    \qquad
    w(z+bx)\defeq T_n(F(x)).
\]
Properties \eqref{chebychev:1} and \eqref{chebychev:2} follow
from the above properties of Chebyshev polynomials, noticing that
$0\leq F(x)\leq 1$ for $\abs{x}\geq 1$ and
$F(x)-1\gtrsim_d \delta$ for $\abs{x}<b'/b$.
Since $\norm{F}_\infty\leq 2$, \eqref{chebychev:3} follows
from the fact that $\abs{T_n}\leq 4^n$ on $[-2,2]$.
Finally, we observe that the Fourier transform of $F$ is the sum
of a Dirac mass at the origin and a smooth function supported
in $B(0,1)$. Since products become convolutions in Fourier space,
the Fourier transform of $F^k$ is a finite measure supported
in $B(0,k)$ for every $k\geq 1$. Thus, \eqref{chebychev:4}
follows by rescaling and using the fact that $T_n$ has degree $n$.

\end{proof}
\begin{rem}
What is really important for applying this lemma is the dependence
on $\delta$ in property \eqref{chebychev:2}.
In fact, this dependence is essentially the best possible for this type of
construction since, for every polynomial $P$ of degree $n$
bounded by $1$ on $[-1,1]$, we have, by the extremal property
of Chebyshev polynomials
\cite[Theorem 1.1.8]{MastroianniMilovanovic2008},
\[
    \abs{P(1+t)}\leq T_n(1+t)\leq e^{n\sqrt{2t}}.
\]
\end{rem}
\begin{proof}[Proof of Lemma \ref{lem:balls}]
    Let $v\defeq wg$, where $w$ is given by Lemma \ref{lem:chebychev} with $n=\lfloor\nu r\ell/8\rfloor$. Notice that $v$ has Fourier support outside of $\Omega$, in fact $\hat v=\hat w*\hat g$ hence $\supp\hat v\subset S(1+n/b)$ and $1+\frac nb<\nu\ell/2$.
We now take $h=\1_E v$. On $\Omega$ we have
$\hat h=\hat v-\widehat{\1_{E^c}v}=-\widehat{\1_{E^c}v}$,
hence, by Lemma \ref{lem:slab} and Plancherel's theorem,
\[
    \norm{v}_{L^2(E)}
    =\norm{h}_2
    \leq e^{C_\nu(1+\delta r\ell)}
    \norm{\widehat{\1_{E^c}v}}_{L^2(\Omega)}
    \leq e^{C_\nu(1+\delta r\ell)}
    \norm{v}_{L^2(E^c)}.
\]
 Using the properties of $w$ and that $E'\subset E$ and $E^c=B\cup B(z,b)^c$ we get that
    \[
        \norm{v}_{L^2(E)}
        \geq \frac12 e^{c_dn\sqrt{\delta}}\norm{g}_{L^2(E')},
        \qquad
        \norm{v}_{L^2(E^c)}
        \leq 4^n\norm{g}_{L^2(B)}+\norm{g}_2,
    \]
    and hence
    \[
        \norm{g}_{L^2(E')}
        \leq 2e^{C_\nu(1+\delta r\ell)-c_dn\sqrt{\delta}}
        \left(4^n\norm{g}_{L^2(B)}+\norm{g}_2\right).
    \]
The key observation is that the factor $\delta$ in the exponent
coming from Lemma \ref{lem:slab} is due to the width of the slab
containing $E$, while Lemma \ref{lem:chebychev} provides a gain
of order $\sqrt{\delta}$. We can thus choose $\delta$ sufficiently small depending only on
$d,\nu$. Noticing that $4^n\leq e^{C'r\ell}$ and summing over a finite number of caps concludes.
\end{proof}

Using this lemma we can finally prove the proposition.
\begin{proof}[Proof of Proposition \ref{prop:weighted-well-spaced}]
    Let $r_j\defeq(1+\sqrt{d})(1+\frac{\delta}{2})^{-j}$, and let $J$ be the first index such that $r_J\leq r$. Then for every $k$ we have
    \[
        Q_k\subset B(x_k,r_0),
        \quad
        B(x_k,r_J)\subset\U_k.
    \]
    Take a Schwartz function $\phi$ with $\supp\hat\phi\subset B(0,1)$ and $\abs{\phi}\geq 1$ on $Q_0$, and let $\phi_k\defeq\phi(\cdot-k)$ be its translate. Let
\[
    w_k\defeq\sup_{x\in Q_k}\frac{1}{1+\dist{x}{F}}.
\]
By the triangle inequality and the rapid decay of $\phi$,
we can find a constant $C_\phi$, independent of $F$, such that
\[
    \sum_k w_k\abs{\phi_k(x)}^2
    \leq \frac{C_\phi^2}{1+\dist{x}{F}}.
\]

    Let $\varepsilon=\frac1{2C_\phi}$, $A_0=1$ and choose
    $R_1,\ldots,R_J\geq 4/\nu$ successively so that each $r_jR_j$
    is sufficiently large for Lemma \ref{lem:balls} to apply and
    \[
        A_{j-1}e^{-cr_jR_j}\leq\frac{\varepsilon}{J},
        \qquad\text{where }A_j\defeq A_{j-1}e^{Cr_jR_j}.
    \]
    Let $R\geq\max_{1\leq j\leq J}R_j$ and assume $S$ is $\nu$-porous on lines from scales $1$ to $R$. Let $\supp\hat g\subset S(1)$. Applying (\ref{eq:enlargement}) for the ball $B(x_k,r_j)$ at scale $R_j$ and multiplying by $A_{j-1}$ we get
    \[
        A_{j-1}\norm{g}_{L^2(B(x_k,r_{j-1}))}
        \leq A_j\norm{g}_{L^2(B(x_k,r_j))}
        +\frac{\varepsilon}{J}\norm{g}_2.
    \]
    Chaining the inequalities for $j=1,\ldots,J$ yields
    \begin{equation}\label{eq:cube-ball}
        \norm{g}_{L^2(Q_k)}
        \leq A_J\norm{g}_{L^2(\U_k)}
        +\varepsilon\norm{g}_2.
    \end{equation}
    Now let $\supp\hat u\subset S$ and set $g_k=\phi_k u$ so that $\supp\widehat{g_k}\subset S(1)$ and \eqref{eq:cube-ball} yields
    \[
        \norm{u}_{L^2(Q_k)}
        \leq A_J\norm{g_k}_{L^2(\U_k)}
        +\varepsilon\norm{g_k}_2.
    \]
      Multiplying by $\sqrt{w_k}$, taking the $\ell^2$ norm in $k$
    and rearranging terms, we obtain
    \[
        \int_{\U}\frac{\abs{u(x)}^2}{1+\dist{x}{F}}dx
        \geq (2C_\phi A_J)^{-2}
        \int_{\R^d}\frac{\abs{u(x)}^2}{1+\dist{x}{F}}dx.
    \]
\end{proof}
\begin{rem}
This proof only really uses porosity at scales
$\mathcal R = (R_j)_j$, which depend only on $d,\nu,r$ and
can be taken to be powers of $2$. Since $\nu$-porosity at
scale $R$ implies $\frac{\nu}{2}$-porosity at scales in
$[R,2R]$, assuming porosity only at dyadic scales is a
marginally weaker hypothesis. The point here is that the
$R_j$ need not be consecutive powers of $2$.
\end{rem}
\section{Proof of the Fractal uncertainty principle}
In this section, we deduce Theorem \ref{thm:fup} from Proposition
\ref{prop:weighted-well-spaced} by an iteration argument, as in
\cite{BourgainDyatlov2018, HanSchlag2020, CohenHigherDimFUP}.
The weighted formulation of Proposition \ref{prop:weighted-well-spaced}
simplifies the argument, since at each step we only change the weight
while keeping the function $f$ fixed. In particular, we avoid having
to keep track of the enlargement of the Fourier support caused by
successive cutoffs.

Suppose $X\neq \emptyset$, and $f\in L^2(\R^d)$ such that $\supp \hat f \subset Y$. We measure the mass of $f$ near the set $X$ through the following quantities:
\[
    s_t(x)\defeq \frac1t \dist{x}{X},\qquad
    M(t) \defeq \int_{\R^d}\frac{\abs{f(x)}^2}{1+s_t(x)}dx.
\]
We have $0<(1+s_t(x))^{-1}\leq 1$ everywhere, with equality when $x\in X$, hence
\[
    \norm{\1_X f}_2^2 \leq M(t) \leq \norm{f}_2^2.
\]
The plan is to prove a single-scale estimate for $M(t)$ of the
form $M(t/2)\leq qM(t)$ for some $0<q<1$ and then iterate it
over the available range of scales to get a gain in $h$,
where the exponent $\beta$ will depend only on $q$.

Fix $r=\nu/4$ and let $R\geq 2$ be as in Proposition
\ref{prop:weighted-well-spaced}.
Fix $hR<t<1$ and consider the function $g\defeq t^{d/2}f(t\cdot)$,
which has the same $L^2$ norm as $f$ and satisfies
$\supp\hat g\subset tY$.
Notice that $tY$ is $\nu$-porous on lines from scales $t$
to $t/h$, and hence from scales $1$ to $R$.

We now want to construct a set $\U$ such that
$t\U\subset\{s_t\geq r\}$.
Let's fix a $k\in\Z^d$. Since $t/2$ is an admissible scale of porosity
for $X$, the ball $B(tk,t/4)$ contains a ball
$B(tx_k,\nu t/2)$ disjoint from $X$.
Set $\U_k\defeq B(x_k,r)$. Then clearly $\U_k\subset Q_k$.
Consider $t\U_k=B(tx_k,tr)$. If $\abs{x-tx_k}<tr$, then
\[
    \dist{x}{X}\geq\dist{tx_k}{X}-\abs{x-tx_k}\geq rt.
\]
We have thus proven the inclusion. We can now apply Proposition \ref{prop:weighted-well-spaced}
with $S=tY$, $F=t^{-1}X$ and our function $g$.
By a change of variables, we obtain
\[
    \int_{t\U}\frac{\abs{f(x)}^2}{1+s_t(x)}dx
    \geq\kappa M(t),
\]
where, keeping track of the constants in the proof of
Proposition \ref{prop:weighted-well-spaced}, one can take
\[
    \kappa=\exp\bigg(-\exp\bigg(
    \frac{C_d|\log\nu|^4}{\nu^2}
    \bigg)\bigg).
\]
Combining this with the fact that $t\U\subset\{s_t\geq r\}$,
we obtain
\begin{equation}\label{eq:integral_s_t}
\int_{\{s_t\geq r\}} \frac{\abs{f(x)}^2}{1+s_t(x)}dx \geq \kappa M(t).
\end{equation}
We prove an elementary bound for $M(t)-M(t/2)$:
\[
M(t)-M(t/2) = \int_{\R^d} \frac{s_t(x)}{1+2s_t(x)}\frac{\abs{f(x)}^2}{1+s_t(x)}dx \geq \frac{r\kappa}{1+2r} M(t),
\]
where we used that $s_{t/2}=2s_t$, that the function $s\mapsto \frac{s}{1+2s}$ is increasing, and (\ref{eq:integral_s_t}).

This yields the desired single-scale estimate for all $hR<t<1$,
\[
    M(t/2)\leq qM(t),
\]
where $q\defeq 1-\frac{r\kappa}{1+2r}\in(0,1)$.
Let $n\geq 0$ be the first integer such that $2^{-(n+1)}\leq hR$. We iterate the above inequality $n$ times to use the available range of $t$ fully. Setting $\beta\defeq -\frac 12 \log_2 q>0$, we obtain
\[
    \norm{\1_X f}_2
    \leq M(2^{-(n+1)})^{1/2}
    \leq 2^{-n\beta}M(1/2)^{1/2}
    \leq (2R)^\beta h^\beta\norm{f}_2.
\]

\appendix
\section{Sketch of the proof of Theorem \ref{thm:thick}}\label{sketch-ls}
The goal of this section is to give a sketch of the proof of the
quantitative Logvinenko-Sereda theorem due to Kovrijkine
\cite{Kovrijkine2001}. We follow his argument in the case
$p=2$, with a few simplifications. See also \cite[proof of (4.1)]{NazarovSodinVolberg2004}
for a similar interpolation argument. We first recall the statement.
\begin{thm}
    There is an absolute constant $C_K\geq 1$ with the following
    property. Let $\gamma\in(0,1]$ and $\ell>0$, and let
    $\mathcal T\subseteq\R$ be a measurable set such that
    $|\mathcal T\cap I|\geq\gamma\ell$ for every interval $I$
    of length $\ell$. If $f\in L^2(\R)$ and $\hat f$ is supported in an interval
    of length $\lambda$, then
    \[
        \norm{f}_{L^2(\mathcal T)}
        \geq \left(\frac{\gamma}{C_K}\right)^{C_K(\ell\lambda+1)}
        \norm{f}_{L^2(\R)}.
    \]
\end{thm}
\begin{proof}
The proof has three steps. First, by using the
condition on the Fourier support, we can get good bounds
for the $L^2$ norms of the derivatives of $f$. These bounds can be
localized to a family of good intervals carrying a fixed proportion
of the total $L^2$ mass of $f$. Then, on each such interval $I$,
we construct a nice interpolating polynomial by using well-spaced
points coming from the thickness condition and show that one can
control the $L^2(I)$ norm of this polynomial in terms of the
$L^2(\mathcal{T}\cap I)$ norm of $f$. Finally, one shows that this
polynomial approximates $f$ sufficiently well on $I$ by using the
bounds obtained in the first step.

In the proof, $C$ will denote a positive absolute constant
whose value may change from line to line.
We can assume, up to multiplying the function by a suitable exponential phase, that $\supp \hat{f}\subset [-\lambda/2,\lambda/2]$.
Let $k$ be a positive integer. By Plancherel's theorem, we have
\[
\norm{f^{(k)}}_{L^2(\R)}\leq (\pi\lambda)^k \norm{f}_{L^2(\R)}.
\]
Now we partition $\R$ into intervals $I$ of length $\ell$. We call an interval good if, for every $k\geq 1$,
\[
\|f^{(k)}\|_{L^2(I)}
\leq(2\pi\lambda)^k\|f\|_{L^2(I)}.
\]
By a standard Chebyshev argument, we have that 
\begin{equation}\label{eq:good intervals}
\sum_{I\text{ good}}\|f\|_{L^2(I)}^2
\geq\frac12\|f\|_{L^2(\mathbb R)}^2.    
\end{equation}
Let $I$ be a good interval and let $n\geq 1$ be an integer. Then, by the fundamental theorem of calculus and the definition
of a good interval, we have
\begin{equation}\label{eq:derivatives}
    \begin{aligned}
        \norm{f^{(n)}}_{L^\infty(I)}
        &\leq \frac{1}{\sqrt{\ell}}\norm{f^{(n)}}_{L^2(I)}
        +\sqrt{\ell}\norm{f^{(n+1)}}_{L^2(I)}\\
        &\leq \frac{(2\pi\lambda)^n(1+2\pi\ell\lambda)}
        {\sqrt{\ell}}\norm{f}_{L^2(I)}.
    \end{aligned}
\end{equation}
Since $|\mathcal{T}\cap I|\geq\gamma\ell$, again by Chebyshev's
inequality, we can choose $n$ points $x_1,\dots,x_n\in\mathcal{T}\cap I$,
separated by at least $\gamma\ell/(4n)$, such that, for all $j=1,\dots,n$, we have
\[
    |f(x_j)|\leq
    \sqrt{\frac{2}{\gamma\ell}}
    \norm{f}_{L^2(\mathcal{T}\cap I)}.
\]
The separation of the points implies that the Lagrange interpolation
polynomial $P_{n-1}$ of $f$ at these points satisfies
\begin{equation}\label{eq:interpolation}
    \norm{P_{n-1}}_{L^2(I)}
    \leq
    \left(\frac{C}{\gamma}\right)^n
    \norm{f}_{L^2(\mathcal{T}\cap I)}.
\end{equation}
Finally, by the remainder estimate for Lagrange interpolation,
we have, for every $x\in I$,
\[
    \abs{f(x)-P_{n-1}(x)}
    \leq \frac{C\ell^n}{n!}\norm{f^{(n)}}_{L^\infty(I)}.
\]
Using \eqref{eq:derivatives}, we get
\[
    \norm{f-P_{n-1}}_{L^2(I)}
    \leq C\frac{(2\pi\ell\lambda)^n}{n!}
    (1+2\pi\ell\lambda)\norm{f}_{L^2(I)}.
\]
By choosing $n\sim\ell\lambda+1$, we can make
the right-hand side smaller than $\frac12\norm{f}_{L^2(I)}$ and the theorem follows from \eqref{eq:interpolation} and \eqref{eq:good intervals}, by squaring and summing over all good intervals.

\end{proof}
\printbibliography

\end{document}